\documentclass[11pt,a4paper]{article}
\usepackage[T1]{fontenc}
\usepackage[utf8]{inputenc}
\usepackage{lmodern}
\usepackage{microtype}
\usepackage[a4paper,margin=1in,footskip=0.3in]{geometry}
\usepackage{amsmath,amssymb,amsthm,mathtools}
\usepackage{graphicx}
\usepackage{booktabs}
\usepackage{placeins}
\usepackage{authblk}
\usepackage{xcolor}
\usepackage[numbers,sort&compress]{natbib}
\usepackage[
  colorlinks=true,
  linkcolor=blue!55!black,
  citecolor=blue!55!black,
  urlcolor=blue!55!black,
  pdftitle={Symmetry and positive definiteness of a two-fluid finite-volume method based on geometric moments},
  pdfauthor={Louis Libat, Can Selcuk, Eric Chenier, Vincent Le Chenadec},
  pdfkeywords={Cut-cell method; two-phase diffusion; finite-volume method; staggered grid; discrete Green identity; summation by parts; Schur complement}
]{hyperref}

\newcommand{\bbR}{\mathbb{R}}
\newcommand{\dd}{\,\mathrm d}
\newcommand{\cM}{\mathcal M}
\newcommand{\cE}{\mathcal E}
\newcommand{\cD}{\mathcal D}
\newcommand{\one}{\mathbf 1}

\newtheorem{theorem}{Theorem}
\newtheorem{proposition}{Proposition}
\newtheorem{lemma}{Lemma}
\theoremstyle{definition}
\newtheorem{assumption}{Assumption}

\providecommand{\doi}[1]{\href{https://doi.org/#1}{\nolinkurl{doi:#1}}}

\providecommand{\keywords}[1]{
  \par\smallskip\noindent\small\textbf{\textit{Keywords:}} #1\normalsize\par
}

\title{\Large\bfseries Symmetry and positive definiteness of a two-fluid finite-volume method based on geometric moments}
\author{Louis Libat\thanks{Corresponding author: \href{mailto:louis.libat2@univ-eiffel.fr}{\texttt{louis.libat2@univ-eiffel.fr}}}}
\author{Can Selçuk}
\author{Eric Chénier}
\author{Vincent Le Chenadec}
\affil{Univ Gustave Eiffel, Univ Paris Est Creteil, CNRS, UMR 8208, MSME, 5 Bd Descartes, 77454 Marne-la-Vallée Cedex 2, France}
\date{December 2026}

\begin{document}
\maketitle

\begin{abstract}
We analyze the two-fluid Cartesian cut-cell finite-volume method of Libat et al.~(2027) for diffusion across a fixed embedded interface with a weighted trace jump of Henry type. The unknowns are phase averages in the cut cells and one-sided averages on the interface, and the directly assembled linear system is not symmetric. Writing the unknowns as piecewise constant functions on the phase cells and interface pieces, and the fluxes on staggered dual cells, we show that the moment-based discrete gradient is the exact adjoint of the bulk and interfacial divergence operators for any interface position. Incorporating the trace law into the discrete space and weighting the two phases by the jump ratio yields an equivalent symmetric positive definite weak formulation, a symmetric positive definite interface Schur complement, and discrete energy decay in the unsteady case. Spectra for a circular interface illustrate these results and the conditioning under mesh refinement and small cut cells.
\end{abstract}

\section{Introduction}
\label{sec:introduction}

Diffusive transport across an internal interface arises in conjugate heat transfer, diffusion across membranes, and two-phase mass transfer. On the interface, the two phases are coupled by normal flux continuity and by a trace relation, either equality or a weighted jump such as Henry's law. Such transmission problems are classically analyzed through non-overlapping domain decomposition and the interface Schur complement, or Dirichlet-to-Neumann operator \cite{toselli_widlund_domain_2005}, a viewpoint also transposed to unfitted discretizations \cite{burman_hybridized_cutfem_2019}.

We study here the structure of the two-fluid Cartesian cut-cell method of \cite{libat_twophase_cutcell_2026} for a fixed interface. Following the embedded-boundary finite-volume approach \cite{johansen_colella_cartesian_1998}, the scheme stores phase averages in the cut cells and one-sided trace averages on the interface, assembling its operators from low-order geometric moments. As directly assembled, the linear system is not symmetric because of the sign of the interfacial flux balance and the jump factor in the trace law. Earlier symmetric Cartesian jump solvers avoid one-sided trace unknowns \cite{crockett_colella_graves_2011,guittet_voronoi_interface_2015}, while symmetry of staggered single-phase cut-cell operators has been observed numerically without proof \cite{quiros_rodriguez_levelset_2025}.

Following the functional framework developed for finite-volume and marker-and-cell (MAC) schemes \cite{eymard_gallouet_herbin_2000,droniou_gdm_2018,chenier_mac_2015,gallouet_mac_2018}, we write unknowns and fluxes as piecewise constant functions on the cut cells, interface pieces, and staggered dual cells. Symmetry then reduces to a discrete Green identity, or summation-by-parts property \cite{hyman_shashkov_adjoint_1997,nordstrom_fv_sbp_2003}, in line with recent cut-cell stability analyses \cite{taylor_chan_cut_dg_2024,petri_dod_stability_2026}.

The paper is organized as follows. Section~\ref{sec:continuous} recalls the continuous problem and its weighted weak form. Section~\ref{sec:discretization} defines the cut-cell geometry, discrete spaces, and operators, and proves the discrete Green identity (Theorem~\ref{thm:green}). Section~\ref{sec:scheme} establishes the symmetric positive definite weak form and interface Schur complement (Propositions~\ref{prop:weak}--\ref{prop:schur}), together with discrete energy decay in the unsteady case. Section~\ref{sec:numerics} illustrates these properties numerically, and Section~\ref{sec:conclusion} concludes.

\section{Continuous problem}
\label{sec:continuous}

For any subset \(E\) of \(\bbR^d\) (\(d\in\{2,3\}\)), we denote by \(\overline E\) its closure, by \(\partial E\) its boundary, by \(\one_E\) its indicator function, and by \(|E|\) its measure (the \(d\)-dimensional volume of a domain or the \((d-1)\)-dimensional area of a surface). Let \(\Omega\subset\bbR^d\) be an open box partitioned into two bounded Lipschitz open subdomains \(\Omega^-\) and \(\Omega^+\) separated by an internal interface \(\Gamma\), such that
\begin{equation}
    \Omega^-\cap\Omega^+=\emptyset,
    \qquad
    \overline\Omega=\overline{\Omega^-}\cup\overline{\Omega^+},
    \qquad
    \Gamma:=\overline{\Omega^-}\cap\overline{\Omega^+}\cap\Omega .
    \label{eq:phases}
\end{equation}
We denote by \(\mathbf n^\pm\) the outward unit normal to \(\Omega^\pm\), so that \(\mathbf n^+=-\mathbf n^-\) almost everywhere on \(\Gamma\). The exterior boundary \(\partial\Omega\) is split into two disjoint, relatively open parts \(\partial\Omega_D\) and \(\partial\Omega_N\), with \(\partial\Omega=\overline{\partial\Omega_D}\cup\overline{\partial\Omega_N}\), corresponding respectively to Dirichlet and Neumann boundary conditions.

We consider the steady two-phase diffusion problem
\begin{alignat}{2}
    &\nabla\cdot\mathbf q^\pm=r^\pm,
    \qquad
    \mathbf q^\pm=-k^\pm\nabla\phi^\pm
    &\qquad&\text{in }\Omega^\pm,
    \label{eq:model}\\
    &\mathbf q^-\cdot\mathbf n^-+\mathbf q^+\cdot\mathbf n^+=0,
    \qquad
    \phi^+-\lambda\,\phi^-=g_\Gamma
    &&\text{on }\Gamma,
    \label{eq:transmission}\\
    &\phi^\pm=g_D\ \text{on }\partial\Omega_D\cap\partial\Omega^\pm,
    \qquad
    \mathbf q^\pm\cdot\mathbf n^\pm=g_N\ \text{on }\partial\Omega_N\cap\partial\Omega^\pm,
    \label{eq:bc}
\end{alignat}
where \(k^\pm>0\) are constant phase diffusivities, \(\lambda>0\) is the partition ratio, \(r^\pm\in L^2(\Omega^\pm)\), \(g_N\in L^2(\partial\Omega_N)\), and \(g_D, g_\Gamma\) are admissible trace data. The unsteady extension, obtained by adding \(\varrho^\pm\partial_t\phi^\pm\) to the left-hand side of \eqref{eq:model}, is treated in Section~\ref{sec:unsteady}.

To write \eqref{eq:model}--\eqref{eq:bc} in a symmetric weak form despite the jump factor \(\lambda\), we introduce the phase weights \(\ell^-:=1\) and \(\ell^+:=1/\lambda\), together with the test space
\begin{equation}
    V_\lambda
    :=
    \bigl\{(\psi^-,\psi^+)\in H^1(\Omega^-)\times H^1(\Omega^+):\
    \psi^+=\lambda\psi^-\ \text{on }\Gamma,\
    \psi^\pm=0\ \text{on }\partial\Omega_D\cap\partial\Omega^\pm\bigr\}.
    \label{eq:V-lambda}
\end{equation}
Multiplying the balance equation in each phase by \(\ell^\pm\psi^\pm\) and integrating by parts gives, for all \(\psi=(\psi^-,\psi^+)\in V_\lambda\),
\begin{equation}
    \sum_\pm\ell^\pm\int_{\Omega^\pm}
    k^\pm\nabla\phi^\pm\cdot\nabla\psi^\pm\dd\mathbf x
    =
    \sum_\pm\ell^\pm\int_{\Omega^\pm}r^\pm\psi^\pm\dd\mathbf x
    -\sum_\pm\ell^\pm\int_{\partial\Omega_N\cap\partial\Omega^\pm}g_N\,\psi^\pm\dd S .
    \label{eq:weak}
\end{equation}
Indeed, the weighting \(\ell^+=1/\lambda\) ensures that \(\ell^-\psi^-=\ell^+\psi^+=\psi^-\) on \(\Gamma\), so that the interfacial terms combine into \(\psi^-(\mathbf q^-\cdot\mathbf n^-+\mathbf q^+\cdot\mathbf n^+)\) and vanish by \eqref{eq:transmission}. Completed by the trace law \(\phi^+-\lambda\phi^-=g_\Gamma\) on \(\Gamma\) and the Dirichlet condition on \(\partial\Omega_D\), the weak formulation \eqref{eq:weak} is posed on \(H^1(\Omega^-)\times H^1(\Omega^+)\): the trace relation is essential, while the flux balance is natural. The discrete analysis below reproduces this exact structure.

\section{Discrete setting, operators and Green identity}
\label{sec:discretization}

To formulate the cut-cell scheme of \cite{libat_twophase_cutcell_2026} in functional form, we place scalar unknowns on the phase cells and interface pieces, and fluxes on staggered dual cells. Both the divergence and the gradient operators are derived from the divergence theorem using the same geometric moments, which leads directly to a discrete Green identity.

\subsection{Mesh, phase cells and dual cells}
\label{sec:geometry}

Let \((\mathbf e_1,\dots,\mathbf e_d)\) denote the canonical basis of \(\bbR^d\), and write \(x_\alpha:=\mathbf x\cdot\mathbf e_\alpha\). Following the notation of \cite{chenier_mac_2015}, the mesh \(\cM\) is a conforming structured partition of \(\Omega\) into open boxes with faces normal to the coordinate axes, so that \(K\cap L=\emptyset\) for \(K\neq L\) and \(\bigcup_{K\in\cM}\overline K=\overline\Omega\). For each cell \(K\in\cM\), we denote by \(\cE(K)\) its \(2d\) faces and by \(\cE:=\bigcup_{K\in\cM}\cE(K)\) the set of all faces. The subset of faces normal to \(\mathbf e_\alpha\) is denoted by \(\cE^{(\alpha)}\). Throughout, whenever a face \(\sigma\) is considered, \(\alpha\in\{1,\dots,d\}\) refers to its orientation (\(\sigma\in\cE^{(\alpha)}\)).

In direction \(\alpha\), a cell \(K\) has a lower face \(\sigma\) and an upper face \(\sigma'\), and we write \(K=[\sigma\sigma']\). The unit normals to these faces pointing out of \(K\) are \(\mathbf n_{K,\sigma}:=-\mathbf e_\alpha\) and \(\mathbf n_{K,\sigma'}:=\mathbf e_\alpha\). An interior face is denoted by \(\sigma=K|L\) when it is the upper face of \(K\) and the lower face of \(L\). We assume that the mesh conforms to the boundary partition, so that the exterior faces split into the disjoint sets of Dirichlet faces \(\cE_D\) (\(\sigma\subset\overline{\partial\Omega_D}\)) and Neumann faces \(\cE_N\) (\(\sigma\subset\overline{\partial\Omega_N}\)).

The interface cuts each cell \(K\) into two phase cells \(K^\pm\) and an interface piece \(\Gamma_K\), and each face \(\sigma\) into two wetted faces \(\sigma^\pm\). The active cells of each phase and the cut cells are collected in \(\cM^\pm\) and \(\cM^\Gamma\):
\begin{equation}
\begin{gathered}
    K^\pm:=K\cap\Omega^\pm,
    \qquad
    \Gamma_K:=K\cap\Gamma,
    \qquad
    \sigma^\pm:=\sigma\cap\overline{\Omega^\pm},
    \\
    \cM^\pm:=\{K\in\cM:|K^\pm|>0\},
    \qquad
    \cM^\Gamma:=\{K\in\cM:|\Gamma_K|>0\}.
\end{gathered}
    \label{eq:phase-cells}
\end{equation}
The definitions below apply identically to each phase \(\pm\). The phase superscript is carried by geometric sets, discrete spaces, and discrete fields, while the discrete operators carry no phase sign since each acts on its argument's phase.

\begin{figure}[htbp]
\centering
\includegraphics[width=\linewidth]{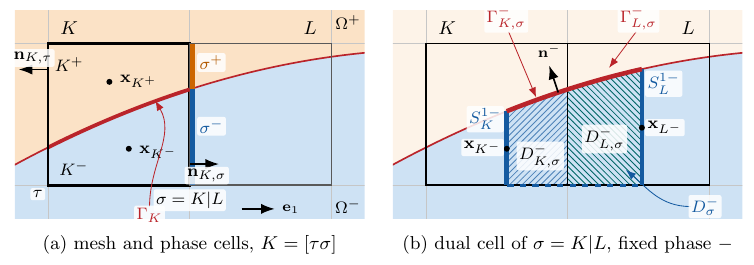}
\caption{Notation in direction \(\mathbf e_1\). (a)~Cell \(K=[\tau\sigma]\) with \(\sigma=K|L\), outward normals, phase cells \(K^\pm\), interface piece \(\Gamma_K\), wetted faces \(\sigma^\pm\), and centers of mass \(\mathbf x_{K^\pm}\). (b)~Fixed phase \(-\): centroidal sections \(S^{1-}_K\), \(S^{1-}_L\), half dual cells \(D^{-}_{K,\sigma}\), \(D^{-}_{L,\sigma}\) (hatched), and their interface pieces \(\Gamma^{-}_{K,\sigma}\), \(\Gamma^{-}_{L,\sigma}\); the dual cell is \(D^{-}_{\sigma}=D^{-}_{K,\sigma}\cup(\sigma\cap\Omega^-)\cup D^{-}_{L,\sigma}\).}
\label{fig:geometry}
\end{figure}

Consider a phase cell \(K\in\cM^\pm\) and a face \(\sigma\in\cE(K)\cap\cE^{(\alpha)}\). Let \(\mathbf x_{K^\pm}\) be the center of mass of \(K^\pm\), and let \(S^{\alpha\pm}_K\) be the section of \(K^\pm\) passing through \(\mathbf x_{K^\pm}\) normal to \(\mathbf e_\alpha\):
\begin{equation}
    \mathbf x_{K^\pm}:=\frac1{|K^\pm|}\int_{K^\pm}\mathbf x\dd\mathbf x,
    \qquad
    S^{\alpha\pm}_K:=\{\mathbf x\in K^\pm:\ x_\alpha=\mathbf x_{K^\pm}\cdot\mathbf e_\alpha\}.
    \label{eq:section}
\end{equation}
As illustrated in Figure~\ref{fig:geometry}(b), this section divides \(K^\pm\) into two half dual cells and \(\Gamma_K\) into two interface pieces. Those lying on the side of \(\sigma\) are
\begin{equation}
    D^{\pm}_{K,\sigma}:=\{\mathbf x\in K^\pm:\ (\mathbf x-\mathbf x_{K^\pm})\cdot\mathbf n_{K,\sigma}>0\},
    \qquad
    \Gamma^{\pm}_{K,\sigma}:=\{\mathbf x\in\Gamma_K:\ (\mathbf x-\mathbf x_{K^\pm})\cdot\mathbf n_{K,\sigma}>0\}.
    \label{eq:half-dual}
\end{equation}
When \(K\notin\cM^\pm\), we set \(D^{\pm}_{K,\sigma}:=\emptyset\) and \(S^{\alpha\pm}_K:=\emptyset\). The dual cell associated with an interior face \(\sigma=K|L\in\cE^{(\alpha)}\) gathers the two adjacent half dual cells,
\begin{equation}
    D^{\pm}_\sigma:=D^{\pm}_{K,\sigma}\cup(\sigma\cap\Omega^\pm)\cup D^{\pm}_{L,\sigma},
    \label{eq:dual}
\end{equation}
while for an exterior face \(\sigma\in\cE(K)\), we set \(D^{\pm}_\sigma:=D^{\pm}_{K,\sigma}\). For each direction \(\alpha\), the dual cells \(\{D^{\pm}_\sigma\}_{\sigma\in\cE^{(\alpha)}}\) partition \(\Omega^\pm\) up to null sets.

The geometric moments used in \cite{libat_twophase_cutcell_2026} are the measures \(|K^\pm|\), \(|\sigma^\pm|\), \(|S^{\alpha\pm}_K|\), \(|D^{\pm}_\sigma|\), and \(|\Gamma_K|\). Since the flux is prescribed on Neumann faces, the set of active faces for each phase is defined as
\begin{equation}
    \cE^\pm:=\{\sigma\in\cE\setminus\cE_N:\ |D^{\pm}_\sigma|>0\}.
    \label{eq:active-faces}
\end{equation}

\begin{assumption}[Geometry]
\label{ass:geometry}
We assume that \(|\Gamma\cap\partial K|=0\) for every \(K\in\cM\). Moreover, for each phase, every \(K\in\cM^\pm\), and every \(\alpha\in\{1,\dots,d\}\), we assume that \(|\Gamma_K\cap\{x_\alpha=\mathbf x_{K^\pm}\cdot\mathbf e_\alpha\}|=0\) and that the divergence theorem holds on each half dual cell \(D^{\pm}_{K,\sigma}\).
\end{assumption}

Under Assumption~\ref{ass:geometry}, the two phases partition each cell and each mesh face up to null sets: \(|K^-|+|K^+|=|K|\), \(|\sigma^-|+|\sigma^+|=|\sigma|\), and \(\cM^\Gamma=\cM^-\cap\cM^+\). In particular, if \(K\notin\cM^\pm\), then \(|\sigma^\pm|=|S^{\alpha\pm}_K|=0\) for every \(\sigma\in\cE(K)\). The next lemma gives the projected-area identity on which the whole discrete structure relies.

\begin{lemma}[Projected interface area and dual cells]
\label{lem:moments}
Under Assumption~\ref{ass:geometry}, for every \(K\in\cM^\pm\) and every \(\sigma\in\cE(K)\cap\cE^{(\alpha)}\),
\begin{enumerate}
    \item[(a)] \(\displaystyle\int_{\Gamma^{\pm}_{K,\sigma}}\mathbf n^\pm\cdot\mathbf n_{K,\sigma}\dd S=|S^{\alpha\pm}_K|-|\sigma^\pm|\);
    \item[(b)] if \(K\notin\cM^\Gamma\), then \(|S^{\alpha\pm}_K|=|\sigma^\pm|\);
    \item[(c)] \(|D^{\pm}_{K,\sigma}|>0\), and consequently \(\cE(K)\setminus\cE_N\subset\cE^\pm\).
\end{enumerate}
\end{lemma}

\begin{proof}
Applying the divergence theorem to the constant vector field \(\mathbf n_{K,\sigma}\) on \(D^{\pm}_{K,\sigma}\) yields
\[
    0=\int_{\partial D^{\pm}_{K,\sigma}}\mathbf n_{K,\sigma}\cdot\mathbf n_{D^{\pm}_{K,\sigma}}\dd S
    =|\sigma^\pm|-|S^{\alpha\pm}_K|+\int_{\Gamma^{\pm}_{K,\sigma}}\mathbf n^\pm\cdot\mathbf n_{K,\sigma}\dd S,
\]
because the outward normal \(\mathbf n_{D^{\pm}_{K,\sigma}}\) equals \(\mathbf n_{K,\sigma}\) on \(\sigma^\pm\), \(-\mathbf n_{K,\sigma}\) on \(S^{\alpha\pm}_K\), \(\mathbf n^\pm\) on \(\Gamma^{\pm}_{K,\sigma}\), and is orthogonal to \(\mathbf e_\alpha\) on the lateral sides. This proves~(a), and~(b) follows immediately since \(\Gamma^{\pm}_{K,\sigma}=\emptyset\) when \(K\notin\cM^\Gamma\). For~(c), the center of mass \(\mathbf x_{K^\pm}\) of an open set \(K^\pm\) of positive measure lies strictly between the two faces of \(K\) normal to \(\mathbf e_\alpha\), so both half dual cells \(D^{\pm}_{K,\sigma}\) have positive volume. Hence \(|D^{\pm}_\sigma|\ge|D^{\pm}_{K,\sigma}|>0\) for every \(\sigma\in\cE(K)\setminus\cE_N\).
\end{proof}

\subsection{Discrete spaces and operators}
\label{sec:operators}

The discrete bulk unknowns, interface traces, and fluxes belong to the piecewise constant spaces
\begin{align}
    X^{\pm}_\cM&:=\Bigl\{\Phi^{\pm}=\sum_{K\in\cM^\pm}\Phi^{\pm}_K\,\one_{K^\pm}:\ \Phi^{\pm}_K\in\bbR\Bigr\}\subset L^2(\Omega^\pm),
    \label{eq:XM}\\
    X_\Gamma&:=\Bigl\{\Phi_\Gamma=\sum_{K\in\cM^\Gamma}\Phi_{\Gamma,K}\,\one_{\Gamma_K}:\ \Phi_{\Gamma,K}\in\bbR\Bigr\}\subset L^2(\Gamma),
    \label{eq:XGamma}\\
    H^{\pm}_\cE&:=\Bigl\{\mathbf Q^{\pm}:\ \mathbf Q^{\pm}\cdot\mathbf e_\alpha=\sum_{\sigma\in\cE^\pm\cap\cE^{(\alpha)}}Q^{\pm}_\sigma\,\one_{D^{\pm}_\sigma},\ Q^{\pm}_\sigma\in\bbR,\ \alpha=1,\dots,d\Bigr\}\subset L^2(\Omega^\pm)^d ,
    \label{eq:HE}
\end{align}
with the convention \(Q^{\pm}_\sigma:=0\) for \(\sigma\notin\cE^\pm\) (in particular on Neumann faces \(\sigma\in\cE_N\)). The linear operators defined below correspond to homogeneous boundary conditions (\(g_D=0\), \(g_N=0\)), as nonzero boundary data only enter the right-hand side of the scheme. Because the phase cells \(K^\pm\), the interface pieces \(\Gamma_K\), and, for each \(\alpha\), the dual cells \(D^{\pm}_\sigma\) are pairwise disjoint, the \(L^2\) inner products on \(X^{\pm}_\cM\), \(X_\Gamma\), and \(H^{\pm}_\cE\) reduce to weighted sums:
\begin{equation}
\begin{gathered}
    \int_{\Omega^\pm}\Phi^{\pm}\,\Psi^{\pm}\dd\mathbf x=\sum_{K\in\cM^\pm}|K^\pm|\,\Phi^{\pm}_K\Psi^{\pm}_K,
    \qquad
    \int_\Gamma\Phi_\Gamma\,\Psi_\Gamma\dd S=\sum_{K\in\cM^\Gamma}|\Gamma_K|\,\Phi_{\Gamma,K}\Psi_{\Gamma,K},
    \\
    \int_{\Omega^\pm}\mathbf Q^{\pm}\cdot\mathbf P^{\pm}\dd\mathbf x=\sum_{\sigma\in\cE^\pm}|D^{\pm}_\sigma|\,Q^{\pm}_\sigma P^{\pm}_\sigma .
\end{gathered}
    \label{eq:products}
\end{equation}

\paragraph{Divergence operators.}
Let \(\mathbf Q^{\pm}\in H^{\pm}_\cE\) and \(K\in\cM^\pm\), with \(K=[\sigma\sigma']\) in direction \(\alpha\) (\(\mathbf n_{K,\sigma}=-\mathbf e_\alpha\), \(\mathbf n_{K,\sigma'}=\mathbf e_\alpha\)). Since \(\Gamma_K\) splits into \(\Gamma^{\pm}_{K,\sigma}\) and \(\Gamma^{\pm}_{K,\sigma'}\) up to a null set, Lemma~\ref{lem:moments}(a) gives the outward normal flux of \(\mathbf Q^{\pm}\) across \(\Gamma_K\):
\begin{equation}
    F^{\pm}_{\Gamma,K}(\mathbf Q^{\pm})
    :=\sum_{\alpha=1}^d\Bigl[(|S^{\alpha\pm}_K|-|\sigma'^\pm|)\,Q^{\pm}_{\sigma'}-(|S^{\alpha\pm}_K|-|\sigma^\pm|)\,Q^{\pm}_\sigma\Bigr],
    \label{eq:iface-flux}
\end{equation}
which vanishes when \(K\notin\cM^\Gamma\) by Lemma~\ref{lem:moments}(b). Adding the wetted-face flux \(\sum_{\alpha=1}^d(|\sigma'^\pm|Q^{\pm}_{\sigma'}-|\sigma^\pm|Q^{\pm}_\sigma)\) cancels the areas \(|\sigma^\pm|\) and \(|\sigma'^\pm|\), leaving \(\sum_{\alpha=1}^d|S^{\alpha\pm}_K|(Q^{\pm}_{\sigma'}-Q^{\pm}_\sigma)\). Dividing by \(|K^\pm|\) and \(|\Gamma_K|\) defines the bulk and interfacial divergence operators of \cite{libat_twophase_cutcell_2026}:
\begin{equation}
\begin{gathered}
    \operatorname{div}_\cM\mathbf Q^{\pm}:=\sum_{K\in\cM^\pm}\frac1{|K^\pm|}\sum_{\alpha=1}^d|S^{\alpha\pm}_K|\,(Q^{\pm}_{\sigma'}-Q^{\pm}_\sigma)\,\one_{K^\pm}\in X^{\pm}_\cM,
    \\
    \operatorname{div}_\Gamma\mathbf Q^{\pm}:=\sum_{K\in\cM^\Gamma}\frac1{|\Gamma_K|}\,F^{\pm}_{\Gamma,K}(\mathbf Q^{\pm})\,\one_{\Gamma_K}\in X_\Gamma .
\end{gathered}
    \label{eq:div}
\end{equation}
We denote by \((\operatorname{div}_\cM\mathbf Q^{\pm})_K\) and \((\operatorname{div}_\Gamma\mathbf Q^{\pm})_K\) their constant values on \(K^\pm\) and \(\Gamma_K\), with \((\operatorname{div}_\Gamma\mathbf Q^{\pm})_K:=0\) for \(K\notin\cM^\Gamma\). By construction, every cell \(K\in\cM^\pm\) satisfies the local flux balance
\begin{equation}
    |K^\pm|(\operatorname{div}_\cM\mathbf Q^{\pm})_K
    =\sum_{\alpha=1}^d\bigl(|\sigma'^\pm|Q^{\pm}_{\sigma'}-|\sigma^\pm|Q^{\pm}_\sigma\bigr)
    +|\Gamma_K|(\operatorname{div}_\Gamma\mathbf Q^{\pm})_K .
    \label{eq:local-balance}
\end{equation}
When \eqref{eq:local-balance} is summed over all \(K\in\cM^\pm\), each interior face \(\sigma=K|L\) appears with opposite signs and the same wetted area \(|\sigma^\pm|\) (which is zero if \(K\) or \(L\) is inactive). Since \(Q^{\pm}_\sigma=0\) on Neumann faces, only Dirichlet boundary faces survive, yielding the discrete conservation identity
\begin{equation}
    \int_{\Omega^\pm}\operatorname{div}_\cM\mathbf Q^{\pm}\dd\mathbf x
    =\int_\Gamma\operatorname{div}_\Gamma\mathbf Q^{\pm}\dd S
    +\sum_{K\in\cM^\pm}\ \sum_{\sigma\in\cE_D\cap\cE(K)\cap\cE^{(\alpha)}}(\mathbf n_{K,\sigma}\cdot\mathbf e_\alpha)\,|\sigma^\pm|\,Q^{\pm}_\sigma .
    \label{eq:conservation}
\end{equation}

\paragraph{Gradient operator.}
The discrete gradient is constructed on each active dual cell \(D^{\pm}_\sigma\), \(\sigma\in\cE^\pm\cap\cE^{(\alpha)}\), from the divergence theorem applied to \(\partial_\alpha\phi\). For an interior face \(\sigma=K|L\), the outward normal to \(D^{\pm}_\sigma\) is \(-\mathbf n_{M,\sigma}\) on \(S^{\alpha\pm}_M\) and \(\mathbf n^\pm\) on \(\Gamma^{\pm}_{M,\sigma}\) (\(M\in\{K,L\}\)), and is orthogonal to \(\mathbf e_\alpha\) on the lateral sides. Approximating \(\phi\) by \(\Phi^{\pm}_M\) on \(S^{\alpha\pm}_M\) and by \(\Phi^{\pm}_{\Gamma,M}\) on \(\Gamma^{\pm}_{M,\sigma}\), and applying Lemma~\ref{lem:moments}(a) with \(\mathbf n_{K,\sigma}=\mathbf e_\alpha=-\mathbf n_{L,\sigma}\), gives
\begin{equation}
\begin{aligned}
    |D^{\pm}_\sigma|\,\nabla_\sigma(\Phi^{\pm},\Phi^{\pm}_\Gamma)
    &:=\sum_{M\in\{K,L\}}\Bigl(-\Phi^{\pm}_M\int_{S^{\alpha\pm}_M}\mathbf n_{M,\sigma}\cdot\mathbf e_\alpha\dd S
    +\Phi^{\pm}_{\Gamma,M}\int_{\Gamma^{\pm}_{M,\sigma}}\mathbf n^\pm\cdot\mathbf e_\alpha\dd S\Bigr)\\
    &\phantom{:}=|S^{\alpha\pm}_L|\,\Phi^{\pm}_L-|S^{\alpha\pm}_K|\,\Phi^{\pm}_K
    +(|\sigma^\pm|-|S^{\alpha\pm}_L|)\,\Phi^{\pm}_{\Gamma,L}-(|\sigma^\pm|-|S^{\alpha\pm}_K|)\,\Phi^{\pm}_{\Gamma,K}.
\end{aligned}
    \label{eq:grad}
\end{equation}
For a Dirichlet face \(\sigma\in\cE_D\cap\cE(K)\cap\cE^{(\alpha)}\), the wetted face \(\sigma^\pm\) replaces the missing neighbor's section. Since the homogeneous boundary value vanishes on \(\sigma^\pm\), only the contribution of cell \(K\) remains:
\begin{equation}
    |D^{\pm}_\sigma|\,\nabla_\sigma(\Phi^{\pm},\Phi^{\pm}_\Gamma)
    :=(\mathbf n_{K,\sigma}\cdot\mathbf e_\alpha)\Bigl((|S^{\alpha\pm}_K|-|\sigma^\pm|)\,\Phi^{\pm}_{\Gamma,K}-|S^{\alpha\pm}_K|\,\Phi^{\pm}_K\Bigr).
    \label{eq:grad-dirichlet}
\end{equation}
No gradient is defined on Neumann faces, where the flux is prescribed and not an unknown. Gathering all active faces yields the discrete gradient of \cite{libat_twophase_cutcell_2026} as a vector field in \(H^{\pm}_\cE\):
\begin{equation}
    \nabla_\cD(\Phi^{\pm},\Phi^{\pm}_\Gamma):=\sum_{\alpha=1}^d\ \sum_{\sigma\in\cE^\pm\cap\cE^{(\alpha)}}\nabla_\sigma(\Phi^{\pm},\Phi^{\pm}_\Gamma)\,\one_{D^{\pm}_\sigma}\,\mathbf e_\alpha .
    \label{eq:grad-functions}
\end{equation}

\subsection{Discrete Green identity}
\label{sec:green}

Because the same centroidal sections \(|S^{\alpha\pm}_K|\) and projected interface areas \(|S^{\alpha\pm}_K|-|\sigma^\pm|\) enter both the divergences \eqref{eq:div} and the gradient \eqref{eq:grad}--\eqref{eq:grad-dirichlet}, the operators are exact adjoints for any position of the interface and of the cell centers of mass.

\begin{theorem}[Discrete Green identity]
\label{thm:green}
Under Assumption~\ref{ass:geometry}, for all \(\Phi^{\pm}\in X^{\pm}_\cM\), \(\Phi^{\pm}_\Gamma\in X_\Gamma\), and \(\mathbf Q^{\pm}\in H^{\pm}_\cE\),
\begin{equation}
    \int_{\Omega^\pm}\nabla_\cD(\Phi^{\pm},\Phi^{\pm}_\Gamma)\cdot\mathbf Q^{\pm}\dd\mathbf x
    =-\int_{\Omega^\pm}\Phi^{\pm}\,\operatorname{div}_\cM\mathbf Q^{\pm}\dd\mathbf x
    +\int_\Gamma\Phi^{\pm}_\Gamma\,\operatorname{div}_\Gamma\mathbf Q^{\pm}\dd S .
    \label{eq:green}
\end{equation}
In other words, \(\nabla_\cD=(-\operatorname{div}_\cM,\operatorname{div}_\Gamma)^*\) with respect to the \(L^2\) inner products \eqref{eq:products}.
\end{theorem}

\begin{proof}
Since both sides of \eqref{eq:green} are linear in \(\mathbf Q^{\pm}\), it suffices to verify the identity for the basis field \(\mathbf Q^{\pm}=\one_{D^{\pm}_\sigma}\mathbf e_\alpha\) associated with an arbitrary active face \(\sigma\in\cE^\pm\cap\cE^{(\alpha)}\) (so \(Q^{\pm}_\sigma=1\) and \(Q^{\pm}_\tau=0\) for \(\tau\neq\sigma\)). By \eqref{eq:products}, the left-hand side of \eqref{eq:green} equals \(|D^{\pm}_\sigma|\,\nabla_\sigma(\Phi^{\pm},\Phi^{\pm}_\Gamma)\). On the right-hand side, \eqref{eq:iface-flux} and \eqref{eq:div} show that only the cells \(K\in\cM^\pm\) having \(\sigma\in\cE(K)\) have nonzero divergences, given by
\[
    |K^\pm|\,(\operatorname{div}_\cM\mathbf Q^{\pm})_K=(\mathbf n_{K,\sigma}\cdot\mathbf e_\alpha)\,|S^{\alpha\pm}_K|,
    \qquad
    |\Gamma_K|\,(\operatorname{div}_\Gamma\mathbf Q^{\pm})_K=(\mathbf n_{K,\sigma}\cdot\mathbf e_\alpha)\,(|S^{\alpha\pm}_K|-|\sigma^\pm|).
\]
Substituting these expressions into \eqref{eq:products} gives
\[
    -\int_{\Omega^\pm}\Phi^{\pm}\,\operatorname{div}_\cM\mathbf Q^{\pm}\dd\mathbf x
    +\int_\Gamma\Phi^{\pm}_\Gamma\,\operatorname{div}_\Gamma\mathbf Q^{\pm}\dd S
    =\sum_{\substack{K\in\cM^\pm\\\sigma\in\cE(K)}}(\mathbf n_{K,\sigma}\cdot\mathbf e_\alpha)\Bigl((|S^{\alpha\pm}_K|-|\sigma^\pm|)\,\Phi^{\pm}_{\Gamma,K}-|S^{\alpha\pm}_K|\,\Phi^{\pm}_K\Bigr),
\]
where any cell \(K\notin\cM^\Gamma\) has no interface contribution because \(|S^{\alpha\pm}_K|=|\sigma^\pm|\) (Lemma~\ref{lem:moments}(b)). For an interior face \(\sigma=K|L\) (with \(\mathbf n_{K,\sigma}\cdot\mathbf e_\alpha=1=-\mathbf n_{L,\sigma}\cdot\mathbf e_\alpha\)), this sum coincides with \eqref{eq:grad}, since any inactive neighbor \(M\notin\cM^\pm\) satisfies \(|S^{\alpha\pm}_M|=|\sigma^\pm|=0\) and contributes nothing to \eqref{eq:grad}. For a Dirichlet face \(\sigma\in\cE_D\), only the single adjacent cell \(K\) enters the sum, which coincides with \eqref{eq:grad-dirichlet}.
\end{proof}

\section{Weak formulation, symmetry and Schur complement}
\label{sec:scheme}

Since \(\cM^\Gamma=\cM^-\cap\cM^+\), both phases share the interface trace space \(X_\Gamma\). We write \(\underline\Phi^\pm:=(\Phi^\pm,\Phi^\pm_\Gamma)\in X^\pm_\cM\times X_\Gamma\) and use the shorthand \(\nabla_\cD\underline\Phi^\pm:=\nabla_\cD(\Phi^\pm,\Phi^\pm_\Gamma)\) and \(\nabla_\sigma\underline\Phi^\pm:=\nabla_\sigma(\Phi^\pm,\Phi^\pm_\Gamma)\). The piecewise constant cell average \(\bar r^\pm\in X^\pm_\cM\) of the source term \(r^\pm\) is defined by
\begin{equation}
    \bar r^\pm:=\sum_{K\in\cM^\pm}\bar r^\pm_K\,\one_{K^\pm},
    \qquad
    \bar r^\pm_K:=\frac1{|K^\pm|}\int_{K^\pm}r^\pm\dd\mathbf x .
    \label{eq:rbar}
\end{equation}

\subsection{Scheme and weak formulation}
\label{sec:weak-form}

With the discrete diffusive flux \(\mathbf Q^\pm:=-k^\pm\nabla_\cD\underline\Phi^\pm\in H^\pm_\cE\), the steady scheme of \cite{libat_twophase_cutcell_2026} for homogeneous boundary and jump data (\(g_D=0\), \(g_N=0\), \(g_\Gamma=0\)) reads
\begin{equation}
    \operatorname{div}_\cM\mathbf Q^\pm=\bar r^\pm\ \text{in }X^\pm_\cM,
    \qquad
    \operatorname{div}_\Gamma\mathbf Q^-+\operatorname{div}_\Gamma\mathbf Q^+=0,
    \qquad
    \Phi^+_\Gamma=\lambda\,\Phi^-_\Gamma\ \text{in }X_\Gamma .
    \label{eq:scheme}
\end{equation}
Nonzero data \((g_D, g_N, g_\Gamma)\) only add known terms to the right-hand side (through boundary data and a lifting of \(g_\Gamma\)), leaving the linear operator unchanged. Multiplying the first two equations of \eqref{eq:scheme} by \(|K^\pm|\) and \(|\Gamma_K|\) recovers the integrated flux balances of \cite{libat_twophase_cutcell_2026}. In particular, the second equation ensures local conservation across each interface piece \(\Gamma_K\), since \(|\Gamma_K|(\operatorname{div}_\Gamma\mathbf Q^-)_K=-|\Gamma_K|(\operatorname{div}_\Gamma\mathbf Q^+)_K\). Summing \eqref{eq:conservation} over both phases with \eqref{eq:scheme} then gives global conservation:
\[
    \sum_\pm\int_{\Omega^\pm}r^\pm\dd\mathbf x
    =\sum_\pm\sum_{K\in\cM^\pm}\ \sum_{\sigma\in\cE_D\cap\cE(K)\cap\cE^{(\alpha)}}(\mathbf n_{K,\sigma}\cdot\mathbf e_\alpha)\,|\sigma^\pm|\,Q^\pm_\sigma .
\]

Mimicking the continuous space \(V_\lambda\) and weak form \eqref{eq:weak} with the same weights \(\ell^-=1\) and \(\ell^+=1/\lambda\), we define the coupled discrete space and the bilinear form
\begin{gather}
    X_\lambda:=\bigl\{\underline\Psi=(\underline\Psi^-,\underline\Psi^+)\in(X^-_\cM\times X_\Gamma)\times(X^+_\cM\times X_\Gamma):\
    \Psi^+_\Gamma=\lambda\,\Psi^-_\Gamma\ \text{on }\Gamma\bigr\},
    \label{eq:Xlambda-space}\\
    a(\underline\Phi,\underline\Psi):=\sum_\pm\ell^\pm\int_{\Omega^\pm}k^\pm\,\nabla_\cD\underline\Phi^\pm\cdot\nabla_\cD\underline\Psi^\pm\dd\mathbf x .
    \label{eq:X-lambda}
\end{gather}
Note that, unlike \(V_\lambda\) in \eqref{eq:V-lambda}, the space \(X_\lambda\) carries no explicit boundary restriction on \(\partial\Omega_D\): the functions of \(X^\pm_\cM\) are piecewise constant on cells, and the homogeneous Dirichlet condition is already enforced inside the discrete gradient \eqref{eq:grad-dirichlet}.

\begin{proposition}[Weak formulation]
\label{prop:weak}
A pair \(\underline\Phi=(\underline\Phi^-,\underline\Phi^+)\) solves \eqref{eq:scheme} if and only if \(\underline\Phi\in X_\lambda\) and
\begin{equation}
    a(\underline\Phi,\underline\Psi)=\sum_\pm\ell^\pm\int_{\Omega^\pm}r^\pm\,\Psi^\pm\dd\mathbf x
    \qquad\forall\,\underline\Psi\in X_\lambda .
    \label{eq:weak-discrete}
\end{equation}
\end{proposition}

\begin{proof}
By \eqref{eq:Xlambda-space}, the trace law \(\Phi^+_\Gamma=\lambda\,\Phi^-_\Gamma\) is equivalent to \(\underline\Phi\in X_\lambda\). Let \(\underline\Psi\in X_\lambda\). Applying Theorem~\ref{thm:green} to \(\underline\Psi^\pm\) and \(\mathbf Q^\pm=-k^\pm\nabla_\cD\underline\Phi^\pm\) yields
\[
    \int_{\Omega^\pm}k^\pm\,\nabla_\cD\underline\Phi^\pm\cdot\nabla_\cD\underline\Psi^\pm\dd\mathbf x
    =\int_{\Omega^\pm}(\operatorname{div}_\cM\mathbf Q^\pm)\,\Psi^\pm\dd\mathbf x
    -\int_\Gamma(\operatorname{div}_\Gamma\mathbf Q^\pm)\,\Psi^\pm_\Gamma\dd S .
\]
Multiplying by \(\ell^\pm\), summing over both phases, and using \(\ell^-\Psi^-_\Gamma=\ell^+\Psi^+_\Gamma=\Psi^-_\Gamma\), we obtain
\begin{equation}
    a(\underline\Phi,\underline\Psi)
    =\sum_\pm\ell^\pm\int_{\Omega^\pm}(\operatorname{div}_\cM\mathbf Q^\pm)\,\Psi^\pm\dd\mathbf x
    -\int_\Gamma\bigl(\operatorname{div}_\Gamma\mathbf Q^-+\operatorname{div}_\Gamma\mathbf Q^+\bigr)\Psi^-_\Gamma\dd S .
    \label{eq:residuals}
\end{equation}
Using \eqref{eq:products} and \eqref{eq:rbar}, equation \eqref{eq:weak-discrete} can be rewritten as
\[
    \sum_\pm\ell^\pm\sum_{K\in\cM^\pm}|K^\pm|\bigl((\operatorname{div}_\cM\mathbf Q^\pm)_K-\bar r^\pm_K\bigr)\Psi^\pm_K
    -\sum_{K\in\cM^\Gamma}|\Gamma_K|\bigl((\operatorname{div}_\Gamma\mathbf Q^-)_K+(\operatorname{div}_\Gamma\mathbf Q^+)_K\bigr)\Psi^-_{\Gamma,K}
    =0
\]
for all \(\Psi^\pm_K,\Psi^-_{\Gamma,K}\in\bbR\). Since the coefficients \(\Psi^\pm_K\) and \(\Psi^-_{\Gamma,K}\) are arbitrary and independent, and the weights \(\ell^\pm\), \(|K^\pm|\), and \(|\Gamma_K|\) are strictly positive, this identity holds if and only if \(\operatorname{div}_\cM\mathbf Q^\pm=\bar r^\pm\) in \(X^\pm_\cM\) and \(\operatorname{div}_\Gamma\mathbf Q^-+\operatorname{div}_\Gamma\mathbf Q^+=0\) in \(X_\Gamma\).
\end{proof}

Identity~\eqref{eq:residuals} explains why the directly assembled matrix of \eqref{eq:scheme} is not symmetric, whereas \eqref{eq:weak-discrete} is: restoring symmetry requires integrating the bulk and interfacial balances by \(|K^\pm|\) and \(|\Gamma_K|\), reversing the sign of the interfacial flux equation, and scaling the \(+\) phase by \(\ell^+=1/\lambda\) to match the jump law.

\subsection{Symmetry and positive definiteness}
\label{sec:spd}

We first record the action of the discrete gradient on constant states.

\begin{lemma}[Constants]
\label{lem:constants}
Let \(\Phi^\pm=c\) on every \(K^\pm\) and \(\Phi^\pm_\Gamma=c\) on \(\Gamma\), with \(c\in\bbR\). Then \(\nabla_\sigma\underline\Phi^\pm=0\) for every interior face \(\sigma=K|L\in\cE^\pm\), and
\[
    |D^\pm_\sigma|\,\nabla_\sigma\underline\Phi^\pm=-(\mathbf n_{K,\sigma}\cdot\mathbf e_\alpha)\,|\sigma^\pm|\,c
\]
for every Dirichlet face \(\sigma\in\cE_D\cap\cE(K)\cap\cE^{(\alpha)}\).
\end{lemma}

\begin{proof}
Let \(\sigma\in\cE^\pm\cap\cE^{(\alpha)}\) and set \(\mathbf Q^\pm=\one_{D^\pm_\sigma}\mathbf e_\alpha\in H^\pm_\cE\). Combining \eqref{eq:products}, Theorem~\ref{thm:green}, and \eqref{eq:conservation} gives
\begin{align*}
    |D^\pm_\sigma|\,\nabla_\sigma\underline\Phi^\pm
    &=\int_{\Omega^\pm}\nabla_\cD\underline\Phi^\pm\cdot\mathbf Q^\pm\dd\mathbf x
    =-c\left(\int_{\Omega^\pm}\operatorname{div}_\cM\mathbf Q^\pm\dd\mathbf x
    -\int_\Gamma\operatorname{div}_\Gamma\mathbf Q^\pm\dd S\right)\\
    &=-c\sum_{K\in\cM^\pm}\ \sum_{\tau\in\cE_D\cap\cE(K)\cap\cE^{(\beta)}}(\mathbf n_{K,\tau}\cdot\mathbf e_\beta)\,|\tau^\pm|\,Q^\pm_\tau .
\end{align*}
If \(\sigma\) is an interior face, every term in the sum vanishes, so \(\nabla_\sigma\underline\Phi^\pm=0\) since \(|D^\pm_\sigma|>0\). If \(\sigma\in\cE_D\cap\cE(K)\cap\cE^{(\alpha)}\), only \(\tau=\sigma\) contributes, which yields the stated formula.
\end{proof}

To identify the kernel of \(a\), we need the discrete gradient to control variations within each phase.

\begin{assumption}[Discrete connectedness]
\label{ass:kernel}
In each phase, \(\nabla_\cD\underline\Phi^\pm=0\) implies that \(\Phi^\pm=c\) on every \(K^\pm\) and \(\Phi^\pm_\Gamma=c\) on \(\Gamma\), for some constant \(c\in\bbR\).
\end{assumption}

Geometrically, Assumption~\ref{ass:kernel} means that the active cells of each phase form a single connected component across active interior faces (no isolated pockets), and that no interfacial unknown \(\Phi^\pm_{\Gamma,K}\) is decoupled from the gradient. A trace unknown could decouple only in a degenerate cell \(K\in\cM^\Gamma\) where the projected areas \(|S^{\alpha\pm}_K|-|\sigma^\pm|\) and \(|S^{\alpha\pm}_K|-|\sigma'^\pm|\) vanish simultaneously in every coordinate direction \(\alpha\).

We say that phase \(\pm\) is \emph{anchored} if it meets the Dirichlet boundary with positive area, that is, if there exists a Dirichlet face \(\sigma\in\cE^\pm\cap\cE_D\) such that \(|\sigma^\pm|>0\).

\begin{proposition}[Symmetric positive definite form]
\label{prop:spd}
Let Assumptions~\ref{ass:geometry} and~\ref{ass:kernel} hold, and suppose \(\cM^\Gamma\neq\emptyset\). Then the bilinear form \(a\) is symmetric on \(X_\lambda\) and satisfies
\begin{equation}
    a(\underline\Psi,\underline\Psi)=\sum_\pm\ell^\pm\int_{\Omega^\pm}k^\pm\,|\nabla_\cD\underline\Psi^\pm|^2\dd\mathbf x\ge0 .
    \label{eq:energy}
\end{equation}
If at least one phase is anchored, then \(a\) is an inner product on \(X_\lambda\). Otherwise, its kernel is spanned by the constant mode \(\underline\Psi^-\equiv1\), \(\underline\Psi^+\equiv\lambda\) (in both bulk and trace components).
\end{proposition}

\begin{proof}
Symmetry and \eqref{eq:energy} follow directly from \eqref{eq:X-lambda} since \(\ell^\pm,k^\pm>0\). Suppose \(\underline\Psi\in X_\lambda\) satisfies \(a(\underline\Psi,\underline\Psi)=0\). Because \(\ell^\pm,k^\pm>0\) and \(|D^\pm_\sigma|>0\) for all \(\sigma\in\cE^\pm\), \eqref{eq:products} and \eqref{eq:energy} imply \(\nabla_\cD\underline\Psi^\pm=0\) in both phases. By Assumption~\ref{ass:kernel}, there exist constants \(c_-,c_+\in\bbR\) such that \(\Psi^\pm=c_\pm\) on every \(K^\pm\) and \(\Psi^\pm_\Gamma=c_\pm\) on \(\Gamma\). Since \(\cM^\Gamma\neq\emptyset\) and \(\Psi^+_\Gamma=\lambda\,\Psi^-_\Gamma\), we deduce \(c_+=\lambda c_-\).

Suppose first that one phase (say \(\pm\)) is anchored, so that \(|\sigma^\pm|>0\) for some \(\sigma\in\cE^\pm\cap\cE_D\cap\cE(K)\cap\cE^{(\alpha)}\). Lemma~\ref{lem:constants} then gives
\[
    0=|D^\pm_\sigma|\,\nabla_\sigma\underline\Psi^\pm
    =-(\mathbf n_{K,\sigma}\cdot\mathbf e_\alpha)\,|\sigma^\pm|\,c_\pm ,
\]
which forces \(c_\pm=0\), and hence \(c_-=c_+=0\) because \(\lambda>0\). Thus \(\underline\Psi=0\), proving that \(a\) is positive definite and therefore an inner product on \(X_\lambda\).

Suppose now that neither phase is anchored, so that \(|\sigma^\pm|=0\) for every \(\sigma\in\cE^\pm\cap\cE_D\). By Lemma~\ref{lem:constants}, the element \(\underline\Psi^-\equiv1\), \(\underline\Psi^+\equiv\lambda\) satisfies \(\nabla_\sigma\underline\Psi^\pm=0\) on every active interior and Dirichlet face, and hence belongs to the kernel of \(a\). Combined with \(c_+=\lambda c_-\), this shows that the kernel of \(a\) is one-dimensional and spanned by this constant mode.
\end{proof}

When at least one phase is anchored, Proposition~\ref{prop:spd} guarantees that the weak problem \eqref{eq:weak-discrete}, and hence the scheme \eqref{eq:scheme}, has a unique solution on the finite-dimensional space \(X_\lambda\). Notice that the unanchored case corresponds precisely to the pure-Neumann problem \(\cE_D=\emptyset\): indeed, if \(\sigma\in\cE_D\cap\cE(K)\), then \(|\sigma^-|+|\sigma^+|=|\sigma|>0\) implies \(|\sigma^\pm|>0\) for at least one phase, hence \(K\in\cM^\pm\) and \(\sigma\in\cE^\pm\) by Lemma~\ref{lem:moments}(c). In that pure-Neumann case, the solution is unique up to a multiple of \((1,\lambda)\) under the compatibility condition \(\sum_\pm\int_{\Omega^\pm}r^\pm\dd\mathbf x=0\).

\subsection{Interface Schur complement}
\label{sec:schur}

We now eliminate the bulk unknowns \(\Phi^\pm\in X^\pm_\cM\) to obtain a reduced equation on the interface trace \(\Phi^-_\Gamma\in X_\Gamma\). Let
\[
    X_{\lambda,0}:=\bigl\{\underline\Psi\in X_\lambda:\ \Psi^\pm_\Gamma=0\bigr\}
\]
denote the subspace of fields with zero interface trace. Given any interface trace \(\eta\in X_\Gamma\), its \emph{discrete harmonic extension} \(\mathcal H\eta=\bigl((\mathcal H\eta)^-,(\mathcal H\eta)^+\bigr)\in X_\lambda\) is defined by prescribing the traces \((\mathcal H\eta)^-_\Gamma=\eta\) and \((\mathcal H\eta)^+_\Gamma=\lambda\eta\), and solving the source-free bulk equation independently in each phase:
\begin{equation}
    \operatorname{div}_\cM\bigl(-k^\pm\nabla_\cD(\mathcal H\eta)^\pm\bigr)=0
    \qquad\text{in }X^\pm_\cM .
    \label{eq:harmonic-strong}
\end{equation}
By \eqref{eq:residuals} tested against functions in \(X_{\lambda,0}\), equation \eqref{eq:harmonic-strong} is equivalent to the \(a\)-orthogonality condition
\begin{equation}
    a(\mathcal H\eta,\underline\Psi_0)=0
    \qquad\forall\,\underline\Psi_0\in X_{\lambda,0} .
    \label{eq:harmonic}
\end{equation}
Under the hypotheses of Proposition~\ref{prop:spd}, the bilinear form \(a\) is always an inner product on \(X_{\lambda,0}\): any \(\underline\Psi_0\in X_{\lambda,0}\) satisfying \(a(\underline\Psi_0,\underline\Psi_0)=0\) is constant in each phase and equal to its zero interface trace, hence \(\underline\Psi_0=0\). Consequently, \(\mathcal H\eta\) exists and is unique for every \(\eta\in X_\Gamma\), even in the pure-Neumann case.

\begin{proposition}[Interface Schur complement]
\label{prop:schur}
Under the hypotheses of Proposition~\ref{prop:spd}, the bilinear form \(s(\eta,\zeta):=a(\mathcal H\eta,\mathcal H\zeta)\) is symmetric on \(X_\Gamma\) and satisfies
\begin{equation}
    s(\eta,\eta)=\min\bigl\{a(\underline\Psi,\underline\Psi):\ \underline\Psi\in X_\lambda,\ \Psi^-_\Gamma=\eta\bigr\},
    \qquad
    s(\eta,\zeta)=\int_\Gamma\sum_\pm k^\pm\operatorname{div}_\Gamma\bigl(\nabla_\cD(\mathcal H\eta)^\pm\bigr)\,\zeta\dd S .
    \label{eq:schur}
\end{equation}
If at least one phase is anchored, then \(s\) is an inner product on \(X_\Gamma\); otherwise, its kernel is spanned by \(\eta\equiv1\). Moreover, \(\underline\Phi\in X_\lambda\) solves \eqref{eq:scheme} if and only if its zero-trace part \(\underline\Phi_0:=\underline\Phi-\mathcal H\Phi^-_\Gamma\in X_{\lambda,0}\) satisfies
\begin{equation}
    a(\underline\Phi_0,\underline\Psi_0)=\sum_\pm\ell^\pm\int_{\Omega^\pm}r^\pm\,\Psi_0^\pm\dd\mathbf x
    \qquad\forall\,\underline\Psi_0\in X_{\lambda,0},
    \label{eq:bulk-part}
\end{equation}
and its interface trace \(\Phi^-_\Gamma\in X_\Gamma\) solves the reduced problem
\begin{equation}
    s(\Phi^-_\Gamma,\zeta)=\sum_\pm\ell^\pm\int_{\Omega^\pm}r^\pm\,Z^\pm\dd\mathbf x
    \qquad\forall\,\zeta\in X_\Gamma ,
    \label{eq:schur-problem}
\end{equation}
where \(Z^\pm\) denote the bulk components of \(\mathcal H\zeta\).
\end{proposition}

\begin{proof}
Symmetry of \(s\) is inherited directly from \(a\). Every \(\underline\Psi\in X_\lambda\) with trace \(\Psi^-_\Gamma=\zeta\) decomposes uniquely as \(\underline\Psi=\mathcal H\zeta+\underline\Psi_0\) with \(\underline\Psi_0\in X_{\lambda,0}\), and likewise \(\underline\Phi=\mathcal H\Phi^-_\Gamma+\underline\Phi_0\). By symmetry of \(a\) and the orthogonality \eqref{eq:harmonic}, the cross terms vanish:
\[
    a(\underline\Phi,\underline\Psi)
    =a(\mathcal H\Phi^-_\Gamma,\mathcal H\zeta)+a(\underline\Phi_0,\underline\Psi_0)
    =s(\Phi^-_\Gamma,\zeta)+a(\underline\Phi_0,\underline\Psi_0) .
\]
Taking \(\underline\Phi=\underline\Psi\) with \(\Psi^-_\Gamma=\eta\) gives \(a(\underline\Psi,\underline\Psi)=s(\eta,\eta)+a(\underline\Psi_0,\underline\Psi_0)\ge s(\eta,\eta)\), with equality when \(\underline\Psi_0=0\), which proves the minimization identity in \eqref{eq:schur}. Furthermore, because \(\underline\Psi\in X_\lambda\) is parameterized by the independent pair \((\zeta,\underline\Psi_0)\in X_\Gamma\times X_{\lambda,0}\), Proposition~\ref{prop:weak} shows that \eqref{eq:scheme} is equivalent to \eqref{eq:bulk-part} (setting \(\zeta=0\)) together with \eqref{eq:schur-problem} (setting \(\underline\Psi_0=0\)).

To obtain the second identity in \eqref{eq:schur}, we apply \eqref{eq:residuals} to \(\underline\Phi=\mathcal H\eta\) and \(\underline\Psi=\mathcal H\zeta\). The bulk integrals vanish by \eqref{eq:harmonic-strong}, and substituting \(\mathbf Q^\pm=-k^\pm\nabla_\cD(\mathcal H\eta)^\pm\) and \((\mathcal H\zeta)^-_\Gamma=\zeta\) leaves only the interface integral.

Finally, \(s(\eta,\eta)=a(\mathcal H\eta,\mathcal H\eta)=0\) holds if and only if \(\mathcal H\eta\) belongs to the kernel of \(a\). If one phase is anchored, Proposition~\ref{prop:spd} gives \(\mathcal H\eta=0\) and thus \(\eta=0\), so \(s\) is an inner product on \(X_\Gamma\). Otherwise, Proposition~\ref{prop:spd} yields \(\mathcal H\eta=c\,(1,\lambda)\) for some \(c\in\bbR\), hence \(\eta\equiv c\). Conversely, \((1,\lambda)\) satisfies \eqref{eq:harmonic} and has zero energy, so \(\mathcal H1=(1,\lambda)\) and \(s(1,1)=0\).
\end{proof}

By the second identity in \eqref{eq:schur}, \(s\) is the discrete Dirichlet-to-Neumann operator on \(\Gamma\): it maps a prescribed interface trace \(\eta\) to the interfacial flux jump of its discrete harmonic extension \(\mathcal H\eta\). Evaluating its action decouples into two independent bulk solves, one in each phase.

\subsection{Unsteady problem and energy decay}
\label{sec:unsteady}

When the storage term \(\varrho^\pm\partial_t\phi^\pm\) (\(\varrho^\pm>0\)) is added to \eqref{eq:model} on a fixed interface, the semi-discrete scheme replaces the first equation of \eqref{eq:scheme} by \(\varrho^\pm\partial_t\Phi^\pm+\operatorname{div}_\cM\mathbf Q^\pm=\bar r^\pm\), while the two interfacial conditions hold at every time \(t\). The argument of Proposition~\ref{prop:weak} applies without change: \(\underline\Phi(t)\in X_\lambda\) satisfies
\begin{equation}
    \sum_\pm\ell^\pm\varrho^\pm\int_{\Omega^\pm}\partial_t\Phi^\pm\,\Psi^\pm\dd\mathbf x
    +a(\underline\Phi,\underline\Psi)
    =\sum_\pm\ell^\pm\int_{\Omega^\pm}r^\pm\,\Psi^\pm\dd\mathbf x
    \qquad\forall\,\underline\Psi\in X_\lambda .
    \label{eq:weak-unsteady}
\end{equation}
For homogeneous data (\(r^\pm=0\), \(g_D=0\), \(g_N=0\), \(g_\Gamma=0\)), choosing \(\underline\Psi=\underline\Phi(t)\) in \eqref{eq:weak-unsteady} and invoking Proposition~\ref{prop:spd} gives the discrete energy identity
\begin{equation}
    \frac{\mathrm d}{\mathrm d t}\,E(\underline\Phi(t))=-a(\underline\Phi(t),\underline\Phi(t))\le0,
    \qquad
    E(\underline\Phi):=\frac12\sum_\pm\ell^\pm\varrho^\pm\int_{\Omega^\pm}\bigl(\Phi^\pm\bigr)^2\dd\mathbf x .
    \label{eq:energy-decay}
\end{equation}

For the \(\theta\)-scheme on a time step \(\Delta t>0\), let \(\underline\Phi^{n+\theta}:=\theta\underline\Phi^{n+1}+(1-\theta)\underline\Phi^n\in X_\lambda\). For homogeneous data, the discrete weak form reads
\[
    \sum_\pm\ell^\pm\varrho^\pm\int_{\Omega^\pm}\frac{\Phi^{\pm,n+1}-\Phi^{\pm,n}}{\Delta t}\,\Psi^\pm\dd\mathbf x
    +a(\underline\Phi^{n+\theta},\underline\Psi)=0
    \qquad\forall\,\underline\Psi\in X_\lambda .
\]
Testing with \(\underline\Psi=\underline\Phi^{n+\theta}\) and using \((\Phi^{\pm,n+1}-\Phi^{\pm,n})\Phi^{\pm,n+\theta}=\frac12\bigl((\Phi^{\pm,n+1})^2-(\Phi^{\pm,n})^2\bigr)+(\theta-\frac12)(\Phi^{\pm,n+1}-\Phi^{\pm,n})^2\) yields
\[
    \frac{E(\underline\Phi^{n+1})-E(\underline\Phi^n)}{\Delta t}
    +\frac{\theta-\tfrac12}{\Delta t}\sum_\pm\ell^\pm\varrho^\pm\int_{\Omega^\pm}\bigl(\Phi^{\pm,n+1}-\Phi^{\pm,n}\bigr)^2\dd\mathbf x
    =-a(\underline\Phi^{n+\theta},\underline\Phi^{n+\theta})\le0 ,
\]
so that \(E(\underline\Phi^{n+1})\le E(\underline\Phi^n)\) unconditionally for every \(\theta\ge\frac12\).

\section{Numerical illustration}
\label{sec:numerics}

Let \(A_\lambda\) denote the matrix of the bilinear form \(a\) in \eqref{eq:X-lambda} with respect to the canonical basis of \(X_\lambda\) formed by the bulk indicators \(\one_{K^\pm}\) and the coupled interface basis functions \((\one_{\Gamma_K},\lambda\one_{\Gamma_K})\). Its size is \(n_{\mathrm{dof}}=\#\cM^-+\#\cM^++n_\gamma\), with \(n_\gamma=\#\cM^\Gamma\). Eliminating the bulk unknowns from \(A_\lambda\) yields the matrix \(S_\Gamma\) of the interface Schur complement \(s\) (Proposition~\ref{prop:schur}) in the basis \(\{\one_{\Gamma_K}\}_{K\in\cM^\Gamma}\).

\begin{figure}[htbp]
\centering
\includegraphics[width=0.84\linewidth]{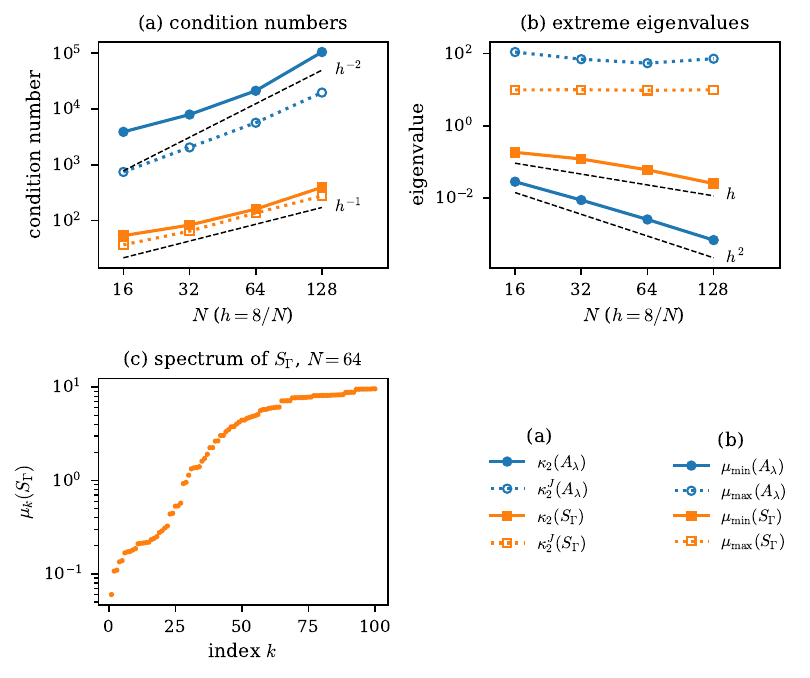}
\caption{Mesh dependence for the circular interface with \(\partial\Omega_D=\partial\Omega\). (a)~Condition numbers before and after Jacobi scaling. (b)~Extreme eigenvalues. (c)~Full spectrum of \(S_\Gamma\) at \(N=64\).}
\label{fig:conditioning}
\end{figure}

We consider \(\Omega=(0,8)^2\) cut by a circle \(\Gamma\) of radius \(r_0\) centered at \((4.1234,\,3.8765)\), enclosing \(\Omega^+\) within \(\Omega^-\), with \(k^-=1\), \(k^+=3\), and \(\lambda=1.7\) on uniform \(N\times N\) grids (\(h=8/N\)). Unless stated otherwise, \(\partial\Omega_D=\partial\Omega\), so phase \(-\) is anchored while phase \(+\) is not. For a symmetric positive definite matrix \(M\), we report the symmetry defect \(\delta_{\mathrm{sym}}(M):=\|M-M^T\|_\infty/\|M\|_\infty\), extreme eigenvalues \(\mu_{\min}(M)\) and \(\mu_{\max}(M)\), spectral condition number \(\kappa_2(M):=\mu_{\max}(M)/\mu_{\min}(M)\), and Jacobi-scaled condition number \(\kappa^J_2(M):=\kappa_2(D^{-1/2}MD^{-1/2})\) where \(D=\operatorname{diag}(M)\). We also monitor the smallest cut fraction \(\chi:=\min_{K\in\cM^\Gamma}\min_\pm |K^\pm|/h^2\). To isolate mesh-size scaling from accidental tiny cut cells in Table~\ref{tab:spectra} and Figure~\ref{fig:conditioning}, for each \(N\) we pick \(r_0\in[1.5,1.5+h]\) maximizing \(\chi\).

\begin{table}[htbp]
\centering\small
\caption{Circular interface, \(\partial\Omega_D=\partial\Omega\): size \(n_{\mathrm{dof}}\) of \(A_\lambda\), number \(n_\gamma\) of interface unknowns, smallest cut fraction \(\chi\), symmetry defect \(\delta_{\mathrm{sym}}\), extreme eigenvalues, and spectral / Jacobi-scaled condition numbers of \(A_\lambda\) and \(S_\Gamma\).}
\label{tab:spectra}
\setlength{\tabcolsep}{3pt}
\resizebox{\linewidth}{!}{\begin{tabular}{r r r c @{\hspace{1.5em}} c c c c @{\hspace{1.5em}} c c c c}
\toprule
\multicolumn{4}{c}{} & \multicolumn{4}{c}{$A_\lambda$} & \multicolumn{4}{c}{$S_\Gamma$}\\
\cmidrule(lr){5-8} \cmidrule(lr){9-12}
$N$ & $n_{\mathrm{dof}}$ & $n_\gamma$ & $\chi$ & $\delta_{\mathrm{sym}}$ & $\mu_{\min}$ & $\mu_{\max}$ & $\kappa_2$ / $\kappa_2^{J}$ & $\delta_{\mathrm{sym}}$ & $\mu_{\min}$ & $\mu_{\max}$ & $\kappa_2$ / $\kappa_2^{J}$\\
\midrule
16 & 312 & 28 & $8.9\cdot10^{-3}$ & $5.4\cdot10^{-18}$ & $2.8\cdot10^{-2}$ & $1.1\cdot10^{2}$ & $3.9\cdot10^{3}$ / $7.4\cdot10^{2}$ & $1.3\cdot10^{-16}$ & $1.8\cdot10^{-1}$ & $9.8\cdot10^{0}$ & $5.3\cdot10^{1}$ / $3.7\cdot10^{1}$\\
32 & 1136 & 56 & $3.3\cdot10^{-2}$ & $4.3\cdot10^{-18}$ & $8.7\cdot10^{-3}$ & $7.0\cdot10^{1}$ & $8.0\cdot10^{3}$ / $2.0\cdot10^{3}$ & $1.9\cdot10^{-16}$ & $1.2\cdot10^{-1}$ & $9.9\cdot10^{0}$ & $8.3\cdot10^{1}$ / $6.4\cdot10^{1}$\\
64 & 4296 & 100 & $7.3\cdot10^{-3}$ & $1.3\cdot10^{-17}$ & $2.5\cdot10^{-3}$ & $5.4\cdot10^{1}$ & $2.1\cdot10^{4}$ / $5.7\cdot10^{3}$ & $1.3\cdot10^{-16}$ & $6.0\cdot10^{-2}$ & $9.6\cdot10^{0}$ & $1.6\cdot10^{2}$ / $1.4\cdot10^{2}$\\
128 & 16776 & 196 & $1.9\cdot10^{-3}$ & $1.0\cdot10^{-17}$ & $6.8\cdot10^{-4}$ & $7.2\cdot10^{1}$ & $1.1\cdot10^{5}$ / $2.0\cdot10^{4}$ & $1.3\cdot10^{-16}$ & $2.5\cdot10^{-2}$ & $9.9\cdot10^{0}$ & $3.9\cdot10^{2}$ / $2.7\cdot10^{2}$\\
\bottomrule
\end{tabular}}
\end{table}

Table~\ref{tab:spectra} confirms Propositions~\ref{prop:spd} and~\ref{prop:schur} across all tested grids: both \(A_\lambda\) and \(S_\Gamma\) are symmetric to machine precision (\(\delta_{\mathrm{sym}}\le 1.9\cdot10^{-16}\)) and strictly positive definite. We also checked the pure-Neumann case (\(\partial\Omega_N=\partial\Omega\)) on the same meshes. In agreement with Propositions~\ref{prop:spd} and~\ref{prop:schur}, the constant mode \(\mathbf v\) corresponding to \((1,\lambda)\) lies in the kernel of \(A_\lambda\) to machine precision (\(\|A_\lambda\mathbf v\|_2/(\|A_\lambda\|_\infty\|\mathbf v\|_2)\le 2.2\cdot10^{-17}\)), \(S_\Gamma\) has a single zero eigenvalue \(|\mu_1|\le 2\cdot10^{-14}\) associated with \(\one\), and all remaining eigenvalues of both matrices are strictly positive.

Figure~\ref{fig:conditioning} displays the mesh dependence of the spectra. While \(n_{\mathrm{dof}}\) grows as \(O(N^2)\) and \(n_\gamma\) only as \(O(N)\), the condition number \(\kappa_2(A_\lambda)\) scales as \(h^{-2}\) whereas \(\kappa_2(S_\Gamma)\) scales as \(h^{-1}\) and remains two to three orders of magnitude smaller (Figure~\ref{fig:conditioning}(a)). As shown in Figure~\ref{fig:conditioning}(b), the largest eigenvalues remain bounded under refinement while \(\mu_{\min}(A_\lambda)\propto h^2\) and \(\mu_{\min}(S_\Gamma)\propto h\). Thus \(A_\lambda\) exhibits the spectral scaling of a volume-integrated Laplacian and \(S_\Gamma\) that of a standard fitted discrete Dirichlet-to-Neumann operator \cite{toselli_widlund_domain_2005}. Figure~\ref{fig:conditioning}(c) shows the full spectrum of \(S_\Gamma\) at \(N=64\): almost all eigenvalues lie between \(10^{-1}\) and \(10\), with only a few smaller modes attached to the smallest cut cells.

\begin{figure}[htbp]
\centering
\includegraphics[width=0.88\linewidth]{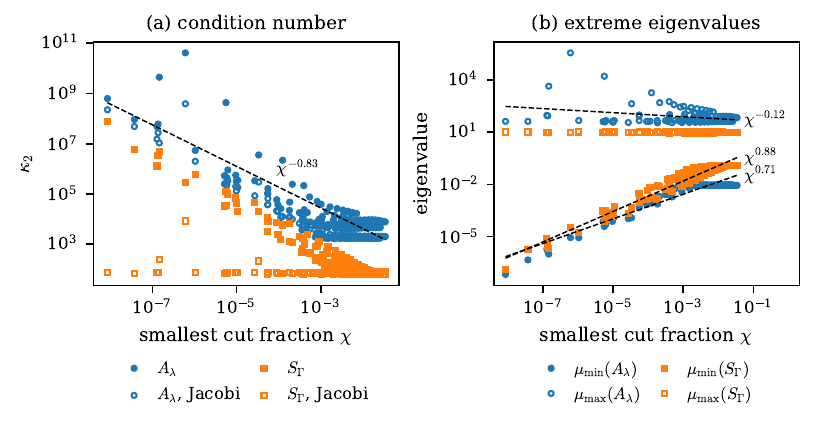}
\caption{Sensitivity to the smallest cut fraction \(\chi\) at \(N=32\). (a)~Condition numbers before and after Jacobi scaling. (b)~Extreme eigenvalues, with dashed least-squares fits.}
\label{fig:cutfraction}
\end{figure}

To assess the effect of arbitrarily small cut cells, we sweep \(r_0\in[1.5,1.5+h]\) at \(N=32\) so that \(\chi\) spans seven orders of magnitude, from \(3.4\cdot10^{-2}\) down to \(8.5\cdot10^{-9}\) (Figure~\ref{fig:cutfraction}). Positive definiteness is preserved throughout, because every active cut cell retains positive geometric moments regardless of its size. As \(\chi\to0\), the smallest eigenvalues decay algebraically (\(\mu_{\min}(A_\lambda)\propto\chi^{0.71}\) and \(\mu_{\min}(S_\Gamma)\propto\chi^{0.88}\)), driving the unscaled condition numbers up to \(\kappa_2(A_\lambda)=4.1\cdot10^{10}\) and \(\kappa_2(S_\Gamma)=7.7\cdot10^7\). Jacobi scaling affects the two operators very differently. On \(A_\lambda\), it reduces the condition number by a median factor of about \(3\) only, leaving severe small-cut-cell ill-conditioning. On \(S_\Gamma\), by contrast, diagonal scaling removes almost all dependence on \(\chi\), keeping \(\kappa^J_2(S_\Gamma)\) nearly flat with a median value of \(69\) across the entire range.

\FloatBarrier
\section{Conclusion}
\label{sec:conclusion}

Written in piecewise constant finite-volume spaces on the phase cells, interface pieces, and staggered dual cells, the two-fluid cut-cell method of \cite{libat_twophase_cutcell_2026} satisfies an exact discrete Green identity for any position of the interface. Incorporating the Henry jump law into the discrete space and weighting the two phases accordingly yields an equivalent symmetric positive definite weak formulation, a symmetric positive definite interface Schur complement, and unconditional discrete energy decay for the unsteady \(\theta\)-scheme with \(\theta\ge\frac12\). These results prove the structural properties previously checked only numerically in \cite{libat_twophase_cutcell_2026}.

These results provide a natural starting point for a convergence analysis built on the discrete energy structure, and for iterative domain-decomposition solvers based on the diagonally preconditioned interface Schur complement, whose condition number remains insensitive to small cut cells.

\par\medskip\noindent\begin{minipage}{\linewidth}\textbf{Declaration of competing interest.} The authors do not work for, advise, own shares in, or receive funds from any organization that could benefit from this article, and have declared no affiliations other than their research organizations.\end{minipage}

\paragraph{Data availability.} The data supporting Section~\ref{sec:numerics} are available from the corresponding author upon request.

\end{document}